\PassOptionsToClass{preprint}{elsarticle}
{elsarticle}}
\documentclass[authoryear,11pt,a4paper,nopreprintline]{elsarticle}
\usepackage[T1]{fontenc}
\usepackage[utf8]{inputenc}
\usepackage[english]{babel}
\usepackage{geometry}
\usepackage{amsmath,amssymb,amsthm,booktabs,graphicx,microtype}
\usepackage{tikz}
\usetikzlibrary{calc}
\usepackage{placeins,float}
\usepackage[hidelinks]{hyperref}
\hypersetup{pdftitle={Exact enumeration and slider resolution for decisions on ordered qualitative scales},
pdfauthor={Rodion Iurev}}
\setcitestyle{authoryear,round,semicolon,aysep={,},yysep={,}}
\journal{European Journal of Operational Research}
\newtheorem{theorem}{Theorem}
\newcommand{\R}{\mathbb R}
\newcommand{\HH}{\mathcal H}
\begin{document}
\begin{frontmatter}
\title{Exact enumeration and slider resolution for decisions on ordered qualitative scales}
\author[presad]{Rodion Iurev}
\ead{rodion.iurev@uva.es}
\affiliation[presad]{organization={PRESAD Research Group, Departamento de Economía Aplicada, Universidad de Valladolid},
addressline={Avda. Valle de Esgueva 6}, city={Valladolid}, postcode={47011}, country={Spain}}
\begin{abstract}
A slider can elicit which pairs of terms on an ordered qualitative scale a respondent considers closer. We characterize the widths of equally spaced grids with fixed endpoints that can represent every metrizable ordinal proximity measure, including those with ties. For five terms, a grid represents all 477 measures precisely when its width is a positive multiple of 840 steps. The smallest such grid has 841 positions. We count strict measures through eleven terms and measures with ties through ten.
\end{abstract}
\begin{keyword}
Decision analysis \sep Ordered qualitative scales \sep Ordinal proximity measures \sep Preference elicitation
\end{keyword}
\end{frontmatter}
\thispagestyle{plain}

\section{Introduction}

A respondent may regard \emph{good} and \emph{very good} as closer in meaning than \emph{poor} and \emph{fair}. An ordinal proximity measure (OPM) records such comparisons across a scale \citep{opm}. \citet{slider} elicited them in two surveys by asking respondents to place terms on a slider. These judgements can affect multicriteria rankings and the outcome of Majority Judgment on a non-uniform scale \citep{mcda,mj}.

Let $\mathcal L=\{l_1,\ldots,l_g\}$ be the terms, ordered from the lowest assessment to the highest, $l_1\prec\cdots\prec l_g$. The degrees of proximity form a separate ordered set $\Delta=\{\delta_1,\ldots,\delta_h\}$, with $\delta_1\succ\cdots\succ\delta_h$. Write $\pi_{rs}=\pi(l_r,l_s)$. The judgement $\pi_{rs}\succ\pi_{tu}$ means that the first pair is perceived as closer, and $\pi_{rs}=\pi_{tu}$ means that the two pairs are perceived as equally close. Write $\pi_{rs}\succeq\pi_{tu}$ if the first pair is at least as close as the second. A map $\pi:\mathcal L\times\mathcal L\to\Delta$ is an OPM when it satisfies the four conditions below. For $g\ge3$ these are the axioms of \citet[Definition~1]{mopm}.
\begin{enumerate}
\item Every degree in $\Delta$ occurs for at least one pair of terms.
\item Reversing a pair preserves its degree, $\pi_{rs}=\pi_{sr}$.
\item A pair has the highest degree $\delta_1$ exactly when $r=s$.
\item For $r<s<t$, both $\pi_{rs}\succ\pi_{rt}$ and $\pi_{st}\succ\pi_{rt}$.
\end{enumerate}
The entries of the matrix $(\pi_{rs})$ are these ordered degrees. We identify degree scales that differ only in the names of their degrees and keep all term labels fixed.

An OPM is \emph{metrizable} (an MOPM) if its comparisons admit a representation by a linear metric on $\mathcal L$ \citep[Definitions~2--3]{mopm}. Equivalently, one can choose real coordinates $x_1<\cdots<x_g$ so that, with $d_{rs}=|x_s-x_r|$,
\begin{equation}\label{eq:rep}
 \pi_{rs}\succ\pi_{tu}\ \Longleftrightarrow\ d_{rs}<d_{tu},
 \qquad
 \pi_{rs}=\pi_{tu}\ \Longleftrightarrow\ d_{rs}=d_{tu}.
\end{equation}
Indeed, linearity means $d_{rt}=d_{rs}+d_{st}$ whenever $r<s<t$, so taking $x_1=0$ and $x_{i+1}=x_i+d_{i,i+1}$ gives one such placement. The coordinates and numerical distances belong to the representation. If $d$ represents $\pi$, so does $\lambda d$ for every $\lambda>0$ \citep[Remark~3]{mopm}. For three terms $A\prec B\prec C$, for example, fix $A$ at 0 and $C$ at 1. Every position $t$ of $B$ with $0<t<1/2$ gives the same judgements $\pi_{AB}\succ\pi_{BC}\succ\pi_{AC}$. Here a single MOPM has infinitely many representations even with both endpoints fixed. The tie $\pi_{AB}=\pi_{BC}$, on the same interval, fixes $B$ at $1/2$.

A measure is \emph{strict} if the $\binom g2$ unordered pairs of distinct terms all have different proximity degrees. A \emph{tie} occurs when two such pairs share a degree. Strict MOPMs correspond to the combinatorial types of Golomb rulers \citep{golomb}. \citet[Table~3.1]{pham} gives 114 strict types for five terms. \citet[Theorem~1]{notik} considers rulers for which each positive difference is at least one and the differences for any two distinct pairs differ by at least one. She proves that the minimum lengths of real and integer rulers agree for two to ten marks. Her Section~5 gives a characteristic-polynomial formula for the strict types at any number of marks and evaluates it through seven marks. \citet[Section~5.1]{obryant} lists 477 realizable weak orders of the pair sums for five terms. By the correspondence in \ref{app:rank}, these earlier counts imply that $477-114=363$ MOPMs have a tie.

In the slider procedure of \citet[Table~1]{slider}, the designer chooses the grid resolution before the respondent places the terms. We characterize the positive integers $G$ for which every MOPM admits a placement on ticks $0,\ldots,G$ that fixes the extreme terms at $0$ and $G$ and preserves every strict comparison and every tie. For $g$ terms, $G$ must be divisible by every integer from 1 to $2^{g-2}$. These conditions suffice with two exceptions. Width 2 fails for three terms and width 12 for four. For five terms the universal widths are precisely the positive multiples of 840.

\section{Choosing the slider resolution}\label{sec:granularity}

Fix the first and last terms at ticks $0$ and $G$. The term positions are integers $0=z_1<\cdots<z_g=G$. There are $G$ equal steps and $G+1$ selectable positions. Call a positive integer width $G$ \emph{universal} if every MOPM on the $g$ labelled terms has at least one representation on these ticks. A representation must preserve each comparison in \eqref{eq:rep}, including equality.

\begin{theorem}\label{th:granularity}
For $g\ge2$ put $m=2^{g-2}$ and let $L_g=\operatorname{lcm}(1,\ldots,m)$. A width $G$ is universal exactly when $L_g\mid G$ and $G\ge G_{\min}(g)$. The smallest universal grid has $G_{\min}(g)+1$ positions, where
\[
 G_{\min}(g)=
 \begin{cases}
  2L_g,&g=3\ \text{or}\ 4,\\
  L_g,&g=2\ \text{or}\ g\ge5.
 \end{cases}
\]
\end{theorem}

For three terms the middle term can lie to the left of the midpoint, at the midpoint, or to its right. With two steps the middle term can occupy only the midpoint. With three steps either strict comparison is possible, but the grid omits the midpoint. Four steps allow all three answers, at ticks 1, 2 and 3. The smallest universal three-term grid therefore has five ticks.

Only the largest power of each prime up to $m$ enters $L_g$. Thus
\[
 L_g=\prod_{p\ \mathrm{prime},\ p\le m}p^{e_p},\qquad p^{e_p}\le m<p^{e_p+1}.
\]
For five terms $m=8$ and $L_5=8\cdot3\cdot5\cdot7=840$. Consider the MOPM represented by $(0,1,2,4,7)$. Its ties $\pi_{AB}=\pi_{BC}$, $\pi_{AC}=\pi_{CD}$ and $\pi_{BD}=\pi_{DE}$ force the successive gaps in every representation to be $a,a,2a,3a$. On an integer grid the first gap $a$ is an integer, so $G=7a$. Even a slider with 1\,000 steps misses this measure. The width 840 satisfies this divisibility and all the others required by Theorem~\ref{th:granularity}.

To recover $\pi$ from the selected ticks, compute $z_s-z_r$ for each pair $r<s$. Assign $\delta_1$ to the diagonal and $\delta_2,\delta_3,\ldots$ to the distinct positive differences in increasing order. Pairs with equal differences receive the same degree \citep[Proposition~2]{mopm}. In the notation of \citet[Section~2.3]{mopm}, the subscripts of $A$ record the degrees of adjacent terms. They need not determine the full matrix. For example, the gap vectors $(1,1,2,3)$ and $(3,3,4,5)$ both give $A_{2234}$. Only the first gives $\pi_{AC}=\pi_{CD}$.

The proof is given in \ref{app:width}.

\section{Counting distinct proximity measures}\label{sec:count}

In a linear representation let $\rho_i=x_{i+1}-x_i>0$ denote the $i$th gap. For $r<s$, $d_{rs}=\sum_{i=r}^{s-1}\rho_i$.

\begin{figure}[H]
\centering
% Figure 1. E1,...,E4 are projections of the four simplex vertices.
% Mij is the midpoint of the edge Ei--Ej. All cuts use barycentric coordinates.
\resizebox{.98\linewidth}{!}{%
\begin{tikzpicture}[x=1cm,y=1cm,font=\small,
  wall/.style={draw=teal!70!black,line width=.55pt},
  frame/.style={draw=black!32,line width=.45pt},
  focus/.style={draw=orange!70!black,fill=orange!24,line width=.85pt},
  sheet/.style={draw=teal!65!black,fill=teal!16,line width=.7pt}]
\def\tetvertices{%
  \coordinate (E1) at (.09,.45); \coordinate (E2) at (.50,.06);
  \coordinate (E3) at (.86,.77); \coordinate (E4) at (.51,.96);
  \foreach \i/\j in {1/2,1/3,1/4,2/3,2/4,3/4}
    \coordinate (M\i\j) at ($(E\i)!.5!(E\j)$);}
\def\tetframe{%
  \draw[frame,dashed] (E1)--(E3);
  \draw[frame] (E1)--(E2)--(E3)--(E4)--cycle (E2)--(E4);}
\def\wallcard#1#2#3#4#5{%
  \begin{scope}[shift={(#1,#2)},x=2.3cm,y=1.12cm]
    \tetvertices\tetframe
    \draw[#5] #3--cycle;
    \node[below,font=\footnotesize] at (.52,.05) {$#4$};
  \end{scope}}
\draw[frame] (0,9.3) rectangle (6.6,12.25);
\draw[frame] (6.8,9.3) rectangle (15.2,12.25);
\node[anchor=west,font=\bfseries] at (.16,11.93) {A\quad Three terms};
\node[anchor=west,font=\bfseries] at (7,11.93) {B\quad Four terms};
\draw[wall,thick] (.75,10.55)--(5.85,10.55);
\foreach \x/\lab in {.75/2,5.85/1} {
  \draw[fill=white] (\x,10.55) circle (1.45pt) node[below=2pt] {$e_{\lab}$};}
\fill[orange!75!black] (3.3,10.55) circle (2pt) node[below=4pt,black] {$\pi_{AB}=\pi_{BC}$};
\node at (2,10.95) {$\pi_{AB}\succ\pi_{BC}$}; \node at (4.65,10.95) {$\pi_{AB}\prec\pi_{BC}$};
\coordinate (T1) at (13.55,9.62); \coordinate (T2) at (8.65,9.62);
\coordinate (T3) at (11.02,11.50);
\draw[wall] (barycentric cs:T3=1)--(barycentric cs:T1=1,T2=1);
\draw[wall] (barycentric cs:T2=1,T3=1)--(barycentric cs:T1=1,T3=1);
\draw[wall] (barycentric cs:T2=1,T3=1)--(barycentric cs:T1=1);
\draw[wall] (barycentric cs:T2=1)--(barycentric cs:T1=1,T3=1);
\draw[wall] (barycentric cs:T1=1,T3=1)--(barycentric cs:T1=1,T2=1);
\draw[orange!75!black,thick] (T3)--($(T1)!.5!(T2)$);
\draw[frame] (T1)--(T2)--(T3)--cycle;
\node[right] at (T1) {$e_1$}; \node[left] at (T2) {$e_2$}; \node[above right] at (T3) {$e_3$};
\draw[frame] (0,-.63) rectangle (15.2,9.1);
\node[anchor=west,font=\bfseries] at (.16,8.75) {C\quad Five terms};
\node at (3.55,8.18) {Position of $X$ in the tetrahedron};
\node at (11.1,8.18) {Inside the plane $\pi_{AB}=\pi_{BC}$};
\begin{scope}[shift={(.45,4.70)},x=5.8cm,y=3.25cm]
  \tetvertices\tetframe
  \draw[focus] (M12)--(E3)--(E4)--cycle;
  \node[left] at (E1) {$e_1$}; \node[below] at (E2) {$e_2$};
  \node[right] at (E3) {$e_3$}; \node[left] at (E4) {$e_4$};
  \node[below left] at (M12) {$m_{12}$};
  \fill (barycentric cs:E1=2,E2=2,E3=3,E4=6) circle (2pt)
    node[right] {$X$};
\end{scope}
\coordinate (T1) at (8.4,4.90); \coordinate (T2) at (14.1,4.90);
\coordinate (T3) at (10.95,7.62);
\draw[wall] (barycentric cs:T3=1)--(barycentric cs:T1=1,T2=1);
\draw[wall] (barycentric cs:T3=1)--(barycentric cs:T1=2,T2=1);
\draw[wall] (barycentric cs:T2=1,T3=1)--(barycentric cs:T1=1,T3=1);
\draw[wall] (barycentric cs:T2=1,T3=1)--(barycentric cs:T1=2,T3=1);
\draw[wall] (barycentric cs:T2=1,T3=1)--(barycentric cs:T1=1);
\draw[wall] (barycentric cs:T2=1)--(barycentric cs:T1=1,T3=1);
\draw[wall] (barycentric cs:T2=1)--(barycentric cs:T1=2,T3=1);
\draw[wall] (barycentric cs:T1=1,T3=1)--(barycentric cs:T1=1,T2=1);
\draw[wall] (barycentric cs:T1=2,T3=1)--(barycentric cs:T1=2,T2=1);
\draw[orange!75!black,thick] (T1)--(T2)--(T3)--cycle;
\node[below] at (T1) {$m_{12}$}; \node[below] at (T2) {$e_3$}; \node[above right] at (T3) {$e_4$};
\draw[white,line width=1.5pt] (T1)--($(T2)!.5!(T3)$);
\draw[black,densely dashed,line width=.65pt] (T1)--($(T2)!.5!(T3)$);
\coordinate (X) at (barycentric cs:T1=4,T2=3,T3=6);
\fill (X) circle (1.8pt);
\draw[black!60,thin] ($(X)+(2pt,2pt)$)--++(.53,.43)
  node[above right,fill=white,inner sep=.65pt,text=black] {$X$};
\wallcard{0.40}{3.12}{(M12)--(E3)--(E4)}{\pi_{AB}=\pi_{BC}}{focus}
\wallcard{3.39}{3.12}{(M12)--(M13)--(E4)}{\pi_{AB}=\pi_{BD}}{sheet}
\wallcard{6.38}{3.12}{(M12)--(M13)--(M14)}{\pi_{AB}=\pi_{BE}}{sheet}
\wallcard{9.37}{3.12}{(M13)--(M23)--(E4)}{\pi_{AC}=\pi_{CD}}{sheet}
\wallcard{12.36}{3.12}{(M13)--(M23)--(M24)--(M14)}{\pi_{AC}=\pi_{CE}}{sheet}
\wallcard{0.40}{1.52}{(M14)--(M24)--(M34)}{\pi_{AD}=\pi_{DE}}{sheet}
\wallcard{3.39}{1.52}{(E1)--(M23)--(E4)}{\pi_{BC}=\pi_{CD}}{sheet}
\wallcard{6.38}{1.52}{(E1)--(M23)--(M24)}{\pi_{BC}=\pi_{CE}}{sheet}
\wallcard{9.37}{1.52}{(E1)--(M24)--(M34)}{\pi_{BD}=\pi_{DE}}{sheet}
\wallcard{12.36}{1.52}{(E1)--(E2)--(M34)}{\pi_{CD}=\pi_{DE}}{sheet}
\wallcard{0.40}{-0.08}{(E2)--(M13)--(E4)}{\pi_{AB}=\pi_{CD}}{sheet}
\wallcard{3.39}{-0.08}{(E2)--(M13)--(M14)}{\pi_{AB}=\pi_{CE}}{sheet}
\wallcard{6.38}{-0.08}{(E2)--(E3)--(M14)}{\pi_{AB}=\pi_{DE}}{sheet}
\wallcard{9.37}{-0.08}{(M24)--(E3)--(M14)}{\pi_{AC}=\pi_{DE}}{sheet}
\wallcard{12.36}{-0.08}{(E1)--(E3)--(M24)}{\pi_{BC}=\pi_{DE}}{sheet}
\end{tikzpicture}}
\caption{Proximity comparisons at unit slider width. The outer boundary of each simplex is excluded because at least one gap is zero there. In C, $m_{12}$ is the midpoint of $e_1e_2$. The dashed line in the enlarged plane marks the additional tie $\pi_{CD}=\pi_{DE}$. Each miniature shows one of the fifteen planes in the same orientation. OpenAI Codex (version 26.1120.6357.0) assisted in preparing the TikZ code.}
\label{fig:sections}
\end{figure}
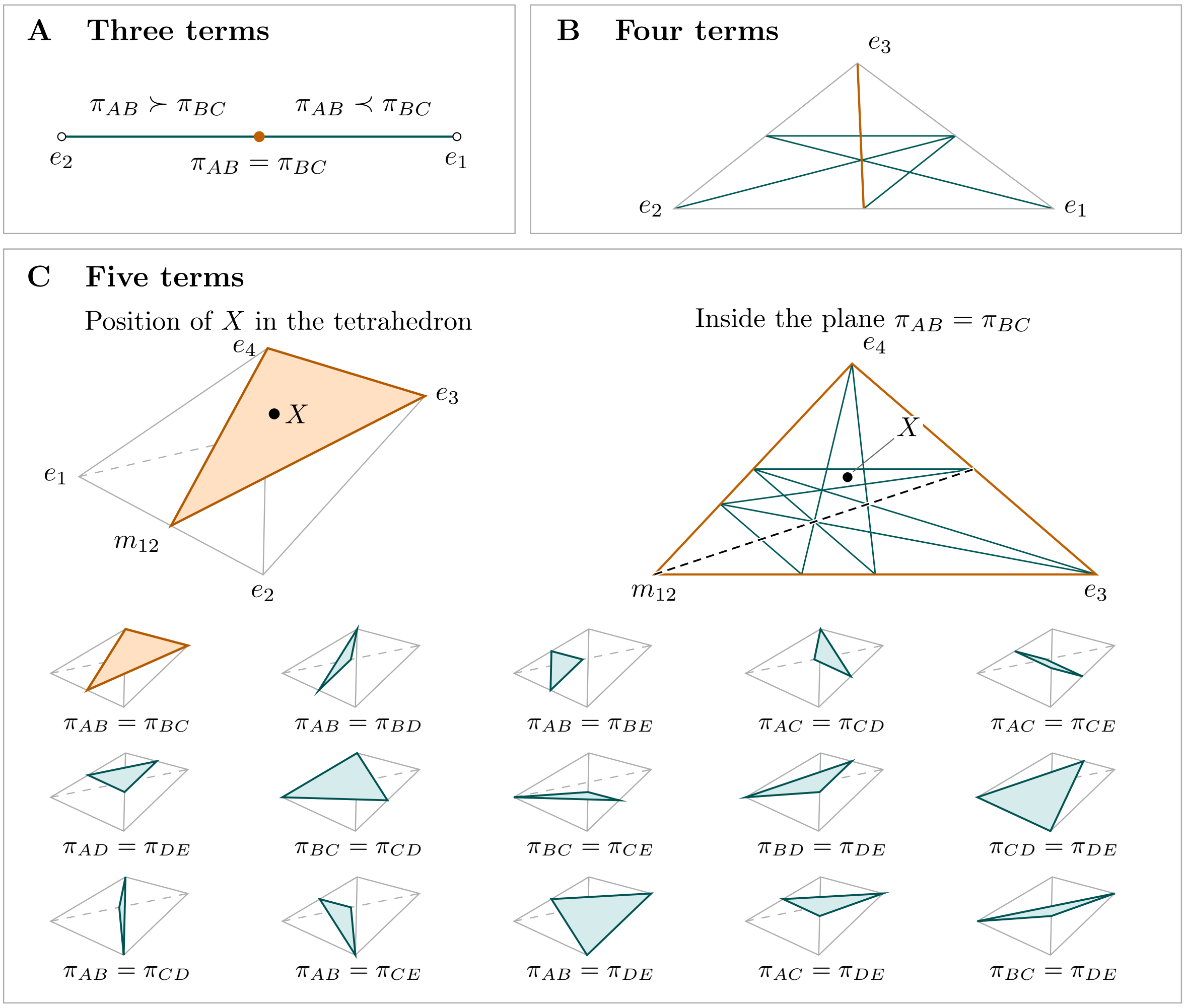

Normalizing the gaps to sum to one gives the segment, triangle and tetrahedron in Figure~\ref{fig:sections}. In panel A the midpoint represents the single tie on three terms. In panel B the five lines give ten open regions, twelve open edges and three interior vertices. The ten regions represent strict measures and the other fifteen faces represent measures with ties.

For panel C, consider the placement $(0,2,4,7,13)$ of $A$ through $E$. Each vertex $e_i$ puts the entire width in gap $i$ and serves as a reference point on the excluded boundary. The successive gaps $(2,2,3,6)$ put the placement at $X=(2e_1+2e_2+3e_3+6e_4)/13$. Its equal first two weights give $\pi_{AB}=\pi_{BC}$. The right-hand view shows the triangular section of this plane inside the tetrahedron. Its dashed line marks where $\pi_{CD}=\pi_{DE}$ as well. At $X$ these two gaps are 3 and 6, so $\pi_{CD}\succ\pi_{DE}$. The point lies on none of the nine lines in this view. The complete proximity order above the diagonal is
\[
 \pi_{AB}=\pi_{BC}\succ\pi_{CD}\succ\pi_{AC}\succ\pi_{BD}
 \succ\pi_{DE}\succ\pi_{AD}\succ\pi_{CE}\succ\pi_{BE}\succ\pi_{AE}.
\]

A tie between two pairs occurs on a hyperplane $d_{rs}=d_{tu}$ in gap space. Let $\HH$ consist of the distinct such hyperplanes meeting the positive cone $C=\R^{g-1}_{>0}$ for distinct unordered pairs of different terms. A proper subinterval is always shorter than the interval containing it. In every comparison that allows equality, cancelling common gaps leaves two disjoint nonempty blocks of consecutive gaps. Three endpoints specify adjacent blocks and four specify separated blocks. The nonzero entries of a normal are $+1$ on the first block and $-1$ on the second, so it determines both blocks up to sign. Each hyperplane meets $C$ because positive gaps can give its two blocks the same total length. This gives the hyperplane count of \citet[Section~3.1]{pham},
\begin{equation}\label{eq:m}
 |\HH|=\binom g3+\binom g4=\binom{g+1}{4}.
\end{equation}

\citet[Theorem~1]{golomb} count integer Golomb rulers of a given length. Their reciprocity formula counts a ruler on a boundary with multiplicity equal to the number of neighbouring strict types. For a proximity measure, each realizable order with a tie contributes once.

Write $V=\R^{g-1}$. A \emph{support} is $V$ or an intersection of hyperplanes in $\HH$ that meets $C$. The support of a gap vector is the intersection of all its tie hyperplanes, with empty intersection interpreted as $V$. Let $R(X)$ count the distinct MOPMs with support $X$. Write $S_g$ for the number of strict MOPMs and $T_g$ for the number with a tie.

\begin{theorem}[Number of proximity measures]\label{th:count}
For every support $X$,
\begin{equation}\label{eq:rec}
 R(X)=1-\sum_{Y\subsetneq X}(-1)^{\dim X-\dim Y}R(Y),
 \qquad
 S_g=R(V),\qquad T_g=\sum_{Y\subsetneq V}R(Y),
\end{equation}
where both sums range over supports.
\end{theorem}
\begin{proof}
Fixing all the proximity comparisons specifies equalities and strict inequalities in the gaps. Their nonempty intersection with $C$ is convex and relatively open in its support, so it is one face. Conversely, every point of a face gives the same comparisons and hence the same matrix.

Give a relatively open face of dimension $k$ weight $(-1)^k$. A hyperplane cutting its interior replaces it by two pieces of dimension $k$ and one of dimension $k-1$, with the same total weight. Hyperplanes that miss or contain the face leave it intact. Cutting $C\cap X$ successively therefore preserves its initial weight $(-1)^{\dim X}$. The faces in it are precisely those supported on $Y\subseteq X$. Hence $(-1)^{\dim X}=\sum_{Y\subseteq X}(-1)^{\dim Y}R(Y)$, which gives \eqref{eq:rec}. The faces supported on $V$ have no ties.
\end{proof}

For five terms there are 15 hyperplanes in four-dimensional gap space. Intersecting them and retaining each subspace that meets $C$ gives 20 lines, 44 planes, 15 three-dimensional supports and $V$. The numbers of faces on these proper supports, grouped by dimension, are 20, 125 and 218. For instance, within $\rho_1=\rho_2$ there are nine lines and nine planes, the latter contributing 31 faces. The recurrence gives $1+31-9=23$ regions there, shown in panel C. Applying it once more in $V$ gives
\[
 S_5=1+218-125+20=114,\qquad T_5=218+125+20=363.
\]

\begin{table}[htbp]
\centering
\caption{Minimum fixed-endpoint grid and number of MOPMs on labelled terms. Here $\Lambda(m)=\operatorname{lcm}(1,\ldots,m)$. The last column gives the number of measures with a tie per strict measure, rounded to two decimals. Symbolic counts are defined in \ref{app:rank}.}
\label{tab:counts}
\small
\setlength{\tabcolsep}{4.5pt}
\begin{tabular}{@{}rrrrrrr@{}}
\toprule
Terms & Steps & Positions & Strict $S_g$ & With a tie $T_g$ & Total & $T_g/S_g$\\
\midrule
2 & 1 & 2 & 1 & 0 & 1 & 0.00\\
3 & 4 & 5 & 2 & 1 & 3 & 0.50\\
4 & 24 & 25 & 10 & 15 & 25 & 1.50\\
5 & 840 & 841 & 114 & 363 & 477 & 3.18\\
6 & $720\,720$ & $720\,721$ & 2\,608 & 15\,795 & 18\,403 & 6.06\\
7 & $\Lambda(32)$ & $\Lambda(32)+1$ & 107\,498 & 1\,183\,725 & 1\,291\,223 & 11.01\\
8 & $\Lambda(64)$ & $\Lambda(64)+1$ & 7\,325\,650 & 144\,088\,821 & 151\,414\,471 & 19.67\\
9 & $\Lambda(128)$ & $\Lambda(128)+1$ & 771\,505\,180 & 26\,972\,446\,111 & 27\,743\,951\,291 & 34.96\\
10 & $\Lambda(256)$ & $\Lambda(256)+1$ & 118\,998\,237\,872 & 7\,406\,561\,232\,939 & 7\,525\,559\,470\,811 & 62.24\\
11 & $\Lambda(512)$ & $\Lambda(512)+1$ & 25\,736\,691\,349\,128 & $E_{11}/11!$ & $S_{11}+T_{11}$ & ---\\
12 & $\Lambda(1024)$ & $\Lambda(1024)+1$ & $W_{12}(0)/12!$ & $E_{12}/12!$ & $S_{12}+T_{12}$ & ---\\
\bottomrule
\end{tabular}
\end{table}

\citet{laaksonen} computed the strict counts for eight and nine terms. OEIS A378609 records the total of 18\,403 for six terms, including ties \citep{oeisweak}. We computed the totals for seven through ten terms and the ten-term strict count by deletion--restriction on the positive gap cone. Each existing region cut by a new hyperplane contributes one additional region. The regions induced on the hyperplane therefore count those cuts. For ten terms we summed the contributions from all 170 orbits of hyperplanes under reversal, with their multiplicities, retaining the original term labels. In each strict ten-term order the 45 old distances leave 46 open intervals for the new last gap. The remaining 120 comparisons contribute the additional regions counted in the supplement.

Let $f_r$ count the faces of codimension $r$, where $r$ is the number of independent equalities on the face. Each face contains the positive scaling ray through any of its points, so its codimension is at most $g-2$. Then $f_0=S_g$ and $T_g=\sum_{r=1}^{g-2}f_r$. Separating even and odd codimensions in $\sum_{r=0}^{g-2}(-1)^rf_r=1$ gives
\begin{equation}\label{eq:tied-strict}
 T_g+1=S_g+2\sum_{\substack{2\le r\le g-2\\r\ {\rm even}}} f_r .
\end{equation}
For five terms the only positive even codimension is two, so $T_5=114-1+2\cdot125=363$. Table~\ref{tab:counts} gives $T_{10}/S_{10}\simeq62.24$. Thus approximately $98.42\%$ of all ten-term MOPMs have a tie, counting each measure once. At eleven terms \eqref{eq:tied-strict} shows that $T_{11}$ is odd. The sum $f_2+f_4+f_6+f_8$ would determine its value. Extending the ten-term orders already shows that more than $85.02\%$ of all eleven-term MOPMs have a tie (see the supporting calculations).

\section{Implications for elicitation}

For five terms the OPM axioms allow 7\,499 measures (see the staircase count in the supplement, based on \citealp{proctor}). Of these, 477 admit a representation on a line. At seven terms full coverage already requires $144\,403\,552\,893\,600$ steps. A grid can offer these settings in software, but the precision with which respondents can place a term on a particular device requires empirical testing.

\section*{Data and code availability}
The electronic supplement contains the integer grids and the Lean~4 proofs \citep{lean} of the counting identities and the width criterion for every finite $g\ge2$. The five-term certificate checks each feasible support and the resulting catalogue. The numerical enumeration for larger scales uses a C++ deletion--restriction program. The archive includes its 110 orbit contributions for nine terms and all 170 for ten. The Lean checker sums the nine-term contributions and checks the ten-term face vector, its alternating sum and its subtotals. For eleven terms the supplement provides the C++ program and the projected hyperplanes for 36 groups. Lean checks the assignment of the 120 comparisons to those groups and the arithmetic that recovers the strict total from their computed contributions.

\appendix
\section{Proof of the slider criterion}\label{app:width}

\emph{Divisibility.} Write $n=g-1$ and $m=2^{g-2}$. For $g\ge3$ begin with marks $0,1,2$. If the last mark is $q$, append either $2q$ or $2q-1$. The last gap equals an earlier distance, from $0$ to $q$ or from $1$ to $q$, respectively. These equalities force the proportions of the whole placement by induction. With $g$ marks the possible endpoints of this construction are exactly the integers $m/2<q\le m$. The initial endpoint is 2 and each $q$ gives the consecutive endpoints $2q-1,2q$. Any integer realization of that measure at width $G$ has first gap $G/q$, hence $q\mid G$. Every positive integer at most $m$ divides some $q$ in the upper half (take its largest multiple at most $m$). Therefore $L_g\mid G$.

\emph{Denominators.} Normalize the gaps to sum to one. The closure $F$ of a face is a polytope whose relative interior represents a single MOPM. At a vertex $v$ choose $n$ independent equations, including the normalization. Each other row either fixes a zero gap or equates the sums of two intervals of gaps. Multilinearity expands the determinant into at most $2^{n-1}=m$ determinants of interval-indicator matrices. Each of these has absolute value at most one. To see this, subtract each preceding column from its successor, working from right to left. Each row then contains at most one $+1$ and one $-1$. Expand along a row with at most one nonzero entry and apply induction. If every row has both entries the row sums are zero. Cramer's rule now bounds the least positive denominator $q_v$ of $v$ by $m$. In particular $q_v\mid L_g$.

\emph{Sufficiency for $g\ge5$.} Choose affinely independent vertices $v_0,\ldots,v_k$ of $F$, where $k=\dim F\le n-1$, and write $q_i=q_{v_i}$. A positive convex combination of these vertices lies in the relative interior of $F$, since no proper face contains them all. For a positive multiple $G$ of $L_g$, set
\[
 c_i=\operatorname{lcm}(q_0,q_i)\quad(1\le i\le k),\qquad
 c_0=G-\sum_{i=1}^{k}c_i .
\]
Distinct denominators have product at most $m(m-1)$, and equal denominators have least common multiple at most $m$. Thus $c_i\le m(m-1)$ for $i>0$. The integers $m,m-1,m-3$ are pairwise coprime, and $m-3>n-1$ for $n\ge4$ (at $n=4$, $m=8$, and $m$ doubles as $n$ increases by one). Hence $G\ge L_g\ge m(m-1)(m-3)>k\,m(m-1)$. Thus $c_0>0$ and $q_0\mid c_0$. The gaps $\sum_i c_iv_i$ are integral, have total width $G$, and after normalization lie in the relative interior of $F$.

\emph{Two, three and four terms.} For two terms there is a single OPM \citep[Remark~4]{scoring}, represented at every positive integer width. For three terms a midpoint requires even $G$. At $G=2$ it is the only interior tick. At every even $G\ge4$, ticks $1,G/2,G-1$ give the three measures. For four terms $L_4=12$, also the least common multiple of the vertex denominators computed by \citet[Section~2]{golomb}. The measure represented by gaps $(2,2,3)$ requires $\rho_2=\rho_1$ and $\rho_1<\rho_3<2\rho_1$. With $2\rho_1+\rho_3=12$ this would give $3<\rho_1<4$, impossible for an integer gap.

Conversely, take $G=12j$ with $j\ge2$. At most three affinely independent vertices are needed, with denominators in $\{1,2,3,4\}$. Group the vertices of denominators $1,2,4$ together and those of denominator 3 separately. If both groups occur, assign total weight 12 to the first and $G-12$ to the second. If only one occurs, give it all the weight. Split each nonempty group's weight into positive multiples of four or three, respectively. This is possible because each total is divisible by the required unit, is at least 12 and must cover at most three vertices. The same convex combination gives integer gaps of total width $G$.\hfill$\square$

\section{A finite rank formula for the counts}\label{app:rank}

For arbitrary labelled coordinates $x_1,\ldots,x_g$, form the arrangement of equalities between two distinct unordered pair sums $x_r+x_s$, allowing $r=s$. Include each distinct hyperplane once. The coordinate equalities $x_r=x_s$ belong to the arrangement. Use one primitive integer normal for each hyperplane and denote their set by $H_g$. Let $B_g\subset H_g$ consist of the coordinate-equality normals. This is the arrangement for labelled Sidon sets in \citet[proof of Theorem~40]{sidon}.

Let $U$ range over the distinct rational spans of subsets of $H_g$, including $0$. With $\langle A\rangle$ the rational span of $A$, put
\[
 W_g(U)=\sum_{A\subseteq H_g\setminus U}
    (-1)^{|A|+\dim(U+\langle A\rangle)-\dim U},
 \qquad E_g=\sum_{\substack{U\ne0\\U\cap B_g=\varnothing}} W_g(U).
\]
For every $g\ge2$ the two counts are given by
\begin{equation}\label{eq:rank}
 S_g=\frac{W_g(0)}{g!},\qquad T_g=\frac{E_g}{g!}.
\end{equation}

The strict formula is the subset expansion of the characteristic-polynomial count in \citet[Section~5]{notik}. For ties, $E_g$ counts the faces on proper supports that allow distinct term positions, across all coordinate orders.

To justify both identities, fix $x_1<\cdots<x_g$. The comparison of two represented distances $d_{rs},d_{tu}$ ($r<s$, $t<u$) has the sign of $(x_s+x_t)-(x_r+x_u)$. Conversely, the sign of $(x_i+x_j)-(x_k+x_l)$ compares $x_i-x_k$ with $x_l-x_j$. The labels fix the signs of both differences. If both have the same nonzero sign, the MOPM compares their absolute values, with the comparison reversed when both are negative. Otherwise the labels alone settle it. When the coordinates are distinct, equal sums indexed by different unordered pairs give two different intervals of the same length. Interchanging the pairs if necessary and sorting each pair gives $i<k\le l<j$ and $d_{ik}=d_{lj}$. Thus the faces in this coordinate order distinguish exactly the MOPMs, ties included.

\citet[Theorem~7.2]{shin} gives bounded-diameter integer representatives preserving the order of pair sums. \citet{zhang} gives diameter bounds for preserving pair-sum equalities while allowing unequal sums to change order. In both problems the final coordinate may depend on the input. Theorem~\ref{th:granularity} determines the exact final coordinates that work for every MOPM when the first is fixed at zero.

On $U^\perp$, imposing the equations in $A$ adds $\dim(U+\langle A\rangle)-\dim U$ independent constraints. Whitney's subset expansion and Zaslavsky's region formula give $W_g(U)$ faces with that support \citep{stanley,zaslavsky}. When two hyperplanes have the same restriction, inclusion--exclusion gives them the net coefficient of a single hyperplane. A support forces two term positions to coincide precisely when $U$ contains a normal from $B_g$. Discard these supports. The remaining faces are distributed equally among the $g!$ orders of the coordinates by permutation of the labels. Full-dimensional faces give the strict measures, and proper supports give those with ties.

\section*{Declaration of generative AI and AI-assisted technologies in the manuscript preparation process}
The author used OpenAI Codex to assist with drafting and editing, the mathematical arguments, the Lean and enumeration code, and the TikZ diagram.


\begin{thebibliography}{}
\bibitem[Beck et~al.(2012)]{golomb}
Beck, M., Bogart, T., \& Pham, T. (2012). Enumeration of Golomb rulers and acyclic orientations of mixed graphs. \emph{The Electronic Journal of Combinatorics, 19}(3), P42. \url{https://doi.org/10.37236/2741}

\bibitem[Bogart \& Woods(2026)]{sidon}
Bogart, T., \& Woods, K. (2026). Counting with two-level polynomials. \emph{The Electronic Journal of Combinatorics, 33}(3), P3.18. \url{https://doi.org/10.37236/14617}

\bibitem[de Moura \& Ullrich(2021)]{lean}
de Moura, L., \& Ullrich, S. (2021). The Lean 4 theorem prover and programming language. In A. Platzer \& G. Sutcliffe (Eds.), \emph{Automated deduction---CADE 28} (pp.~625--635). Springer. \url{https://doi.org/10.1007/978-3-030-79876-5_37}

\bibitem[García-Lapresta \& González del Pozo(2019)]{mcda}
García-Lapresta, J.~L., \& González del Pozo, R. (2019). An ordinal multi-criteria decision-making procedure under imprecise linguistic assessments. \emph{European Journal of Operational Research, 279}(1), 159--167. \url{https://doi.org/10.1016/j.ejor.2019.05.015}

\bibitem[García-Lapresta \& González del Pozo(2023)]{scoring}
García-Lapresta, J.~L., \& González del Pozo, R. (2023). Using scoring functions in a group decision-making procedure with heterogeneous experts and qualitative assessments. \emph{International Journal of Approximate Reasoning, 161}, 109004. \url{https://doi.org/10.1016/j.ijar.2023.109004}

\bibitem[García-Lapresta et~al.(2018)]{mopm}
García-Lapresta, J.~L., González del Pozo, R., \& Pérez-Román, D. (2018). Metrizable ordinal proximity measures and their aggregation. \emph{Information Sciences, 448--449}, 149--163. \url{https://doi.org/10.1016/j.ins.2018.03.034}

\bibitem[García-Lapresta et~al.(2025)]{slider}
García-Lapresta, J.~L., Iurev, R., \& Pérez-Román, D. (2025). Managing perceptions on the linguistic terms of qualitative scales. \emph{Expert Systems with Applications, 261}, 125501. \url{https://doi.org/10.1016/j.eswa.2024.125501}

\bibitem[García-Lapresta \& Marques Pereira(2022)]{mj}
García-Lapresta, J.~L., \& Marques Pereira, R.~A. (2022). An extension of Majority Judgment to non-uniform qualitative scales. \emph{European Journal of Operational Research, 301}(2), 667--674. \url{https://doi.org/10.1016/j.ejor.2021.11.002}

\bibitem[García-Lapresta \& Pérez-Román(2015)]{opm}
García-Lapresta, J.~L., \& Pérez-Román, D. (2015). Ordinal proximity measures in the context of unbalanced qualitative scales and some applications to consensus and clustering. \emph{Applied Soft Computing, 35}, 864--872. \url{https://doi.org/10.1016/j.asoc.2015.02.035}

\bibitem[Laaksonen(2019)]{laaksonen}
Laaksonen, A. (2019). \emph{Counting orderings of sums}. University of Helsinki. \url{https://www.cs.helsinki.fi/u/ahslaaks/orderings.html}

\bibitem[Notik(2026)]{notik}
Notik, E. (2026). \emph{Golomb rulers with real marks: the real and integer optima agree up to ten marks} (Version 3). arXiv preprint. \url{https://arxiv.org/abs/2611.22656v3}

\bibitem[O'Bryant(2025)]{obryant}
O'Bryant, K. (2025). \emph{Visualizing the sum-product conjecture} (Version 2). arXiv. \url{https://doi.org/10.48550/arXiv.2411.08139}

\bibitem[OEIS Foundation Inc.(n.d.)]{oeisweak}
OEIS Foundation Inc. (n.d.). Sequences \href{https://oeis.org/A237749}{A237749} and \href{https://oeis.org/A378609}{A378609}. \emph{The On-Line Encyclopedia of Integer Sequences}.

\bibitem[Pham(2011)]{pham}
Pham, T. (2011). \emph{Enumeration of Golomb rulers} (Master's thesis). San Francisco State University. \url{https://matthbeck.github.io/teach/masters/tu.pdf}

\bibitem[Proctor(1988)]{proctor}
Proctor, R.~A. (1988). Odd symplectic groups. \emph{Inventiones Mathematicae, 92}, 307--332. \url{https://doi.org/10.1007/BF01404455}

\bibitem[Shin(2026)]{shin}
Shin, H. (2026). \emph{Iterated-sumset spectra: The complete exponent law and its rank geometry}. arXiv. \url{https://doi.org/10.48550/arXiv.2609.01690}

\bibitem[Stanley(2007)]{stanley}
Stanley, R.~P. (2007). An introduction to hyperplane arrangements. In E.~Miller, V.~Reiner, \& B.~Sturmfels (Eds.), \emph{Geometric combinatorics} (pp.~389--496). American Mathematical Society. \url{https://doi.org/10.1090/pcms/013/08}

\bibitem[Zaslavsky(1975)]{zaslavsky}
Zaslavsky, T. (1975). \emph{Facing up to arrangements: Face-count formulas for partitions of space by hyperplanes}. Memoirs of the American Mathematical Society, 1(154). \url{https://doi.org/10.1090/memo/0154}

\bibitem[Zhang(2026)]{zhang}
Zhang, E. (2026). \emph{Sharp order-preserving integer models for short additive equalities} (Version 2). arXiv preprint. \url{https://arxiv.org/abs/2609.08915v2}

\end{thebibliography}
\end{document}

\maketitle
\section{Ordinal proximity measures beyond linear scales}
An ordinal proximity measure (OPM) assigns ordered proximity degrees to pairs of terms. The diagonal has degree $\delta_1$. For a pair of different terms, a smaller positive rank means closer proximity. An OPM is metrizable if the terms admit a placement on a line in which $\pi_{rs}\succ\pi_{tu}$ holds exactly when $d_{rs}<d_{tu}$, with $d$ denoting distance in that placement.
For comparison consider $P(\mathcal L)$, the full family of OPMs \citep{opm,mopm}. Let $\mathcal I_g=\{(r,s):1\le r<s\le g\}$. For each $(r,s)\in\mathcal I_g$, encode $\pi_{rs}=\delta_j$ by the positive rank $j-1$. The proximity axioms require the rank to increase strictly under proper interval inclusion. Any assignment with this property gives an OPM after the occupied ranks are numbered consecutively and the diagonal is filled with $\delta_1$. Put $n=g-1$ and $N=\binom g2$. Let $F(t)$ count assignments from $\mathcal I_g$ into $\{1,\ldots,t\}$ respecting strict inclusion, with unused ranks allowed. Then $F(t)=0$ for $0\le t<n$. For $t\ge n$,
\[
 F(t)=\prod_{1\le i\le j\le n}\frac{2(t-n)+i+j}{i+j}.
\]
For interval $(r,s)$ subtract $s-r$ from its rank. Inclusion chains below and above $(r,s)$ bound the result between zero and $t-n$. Store it in cell $(r,g+1-s)$ of the staircase $(n,n-1,\ldots,1)$. The entries weakly decrease along rows and columns. Adding $s-r$ to each entry recovers the ranks. For $t>n$, the displayed product is the specialization $p=1$, $r=n$, $m=t-n$ of \citet[Corollary~4.1, p.~320]{proctor}. When $t=n$, the staircase is filled with zeros in exactly one way and every factor equals one.

The formal proof counts the same fillings by lattice paths. For $b=t-n$ and indices $0\le i,j<n$, a path from start $j$ to endpoint $i$ takes $b+n-i$ steps, exactly $b+i-j$ of them horizontal. Its horizontal steps can be chosen in $\binom{b+n-i}{b+i-j}$ ways, with out-of-range coefficients set to zero. Index paths by their endpoints. At the latest time when two paths meet, select a colliding pair by a fixed rule and exchange their prefixes. Their suffixes and the set of colliding pairs at that time are unchanged. Repeating the exchange therefore recovers the original family, while a single exchange reverses the permutation sign. The surviving families match starts to endpoints in order and encode the staircase fillings row by row. Evaluation of the determinant gives the product above.

Inclusion--exclusion over unused ranks gives $A_k=\sum_{t=0}^k(-1)^{k-t}\binom kt F(t)$ for exactly $k$ occupied positive ranks. Thus $A_N$ counts strict OPMs and $\sum_{k=n}^{N-1}A_k$ counts those with a tie. The product is a polynomial in $t$ of degree $N$. It vanishes also at $t=0,\ldots,n-1$ by the factor with $i=j=n-t$. Its $N$th forward difference is $N!$ times its leading coefficient, giving $A_N=2^N N!/\prod_{1\le i\le j\le n}(i+j)$.

For five terms this gives 768 strict OPMs and 6\,731 OPMs with ties, hence $|P(\mathcal L)|=7\,499$. Of these, $|M(\mathcal L)|=477$ have a representation on a line. Elicitation by positions on a single slider therefore covers a proper subset of the perceptions permitted by the OPM axioms.

\section{Divisibility examples for fixed-endpoint sliders}
On a scale of $g$ terms write $\rho_r>0$ for gap $r$, $d_{rs}=\sum_{i=r}^{s-1}\rho_i$ for the distance between two terms, and $G=\sum_r\rho_r$ for the width in equal steps.
\subsection{Four five-term measures that force divisors}
Consider the four MOPMs represented by successive gap vectors $(\rho_1,\rho_2,\rho_3,\rho_4)$ equal to
\[
 (1,1,1,2),\quad (1,1,2,2),\quad (1,1,2,3),\quad (1,1,2,4).
\]
All four have $\rho_2=\rho_1$. In the first, $\rho_3=\rho_1$ and $\rho_4=\rho_1+\rho_2$. In the other three, $\rho_3=\rho_1+\rho_2$ and $\rho_4$ equals $\rho_3$, $\rho_2+\rho_3$ and $\rho_1+\rho_2+\rho_3$, respectively. Each equality compares two distances and must therefore hold in every realization of the same MOPM. The total widths are $5\rho_1,6\rho_1,7\rho_1,8\rho_1$. A universal integer width must be divisible by 5, 6, 7 and 8, equivalently by $2^3\cdot3\cdot5\cdot7=840$.
\subsection{A six-term example with one free position}
The divisor forced by a tie can persist along a whole segment of normalized layouts. For example, the six-term layouts
\[
 \boldsymbol{x}=(0,4,8,16,21,28),\qquad \boldsymbol{y}=(0,8,16,32,43,56)
\]
have the following global indices of $\pi_{rs}$ above the diagonal, in lexicographic order of $(r,s)$,
\[
 (2,5,8,11,13,\ 2,6,9,12,\ 5,7,10,\ 3,6,\ 4).
\]
After normalization by their widths, the fifth positions are $42/56$ and $43/56$. Convexity puts the segment joining these distinct configurations in the same face. In every realization, the terms $l_1,l_2,l_3,l_4,l_6$ have positions relative to $l_1$ proportional to $(0,1,2,4,7)$. Indeed $\rho_2=\rho_1$, $\rho_3=\rho_1+\rho_2$ and $d_{46}=d_{24}=3\rho_1$. The full width is $7\rho_1$. Every integer realization on this positive-dimensional face therefore has width divisible by seven.

\section{Numerical checks}
\subsection{The five-term supports}
The five-term certificate groups the supports by dimension in the four-dimensional gap space. The multiplicities below specify the numbers of measures on individual supports.
\begin{center}
\begin{tabular}{r r l r}
Dimension & Supports & Measures per support $\times$ multiplicity & Measures\\ \hline
1 & 20 & $1\times20$ & 20\\
2 & 44 & $2\times20,\ 3\times15,\ 4\times5,\ 5\times4$ & 125\\
3 & 15 & $10\times4,\ 12\times5,\ 14\times1,\ 17\times2,\ 23\times2,\ 24\times1$ & 218\\
4 & 1 & $1+218-125+20$ & 114
\end{tabular}
\end{center}
\subsection{Face counts for eight to ten terms}
Let $f_r$ count the faces of codimension $r$ in the positive cone of gaps. Each face represents one MOPM. Thus $f_0$ is the strict count and the sum of the remaining entries counts the measures with ties.
\begin{center}
\begin{tabular}{rrrr}
$r$ & Eight terms & Nine terms & Ten terms\\ \hline
0 & 7\,325\,650 & 771\,505\,180 & 118\,998\,237\,872\\
1 & 30\,297\,010 & 3\,788\,391\,570 & 678\,438\,059\,992\\
2 & 50\,041\,688 & 7\,703\,908\,800 & 1\,644\,999\,345\,364\\
3 & 41\,688\,361 & 8\,332\,992\,230 & 2\,200\,977\,223\,350\\
4 & 18\,078\,068 & 5\,106\,464\,823 & 1\,760\,650\,061\,236\\
5 & 3\,721\,864 & 1\,733\,613\,425 & 850\,099\,233\,717\\
6 & 261\,830 & 290\,096\,843 & 236\,467\,424\,253\\
7 & --- & 16\,978\,420 & 33\,265\,218\,346\\
8 & --- & --- & 1\,664\,666\,681\\
\hline 
Total & 151\,414\,471 & 27\,743\,951\,291 & 7\,525\,559\,470\,811
\end{tabular}
\end{center}
The C++ counter stores primitive extreme rays of each section of the nonnegative gap cone. A form cuts the interior of a full-dimensional chamber in its support precisely when it takes both signs on the generating rays of its closure. Adjacent rays with opposite signs generate new rays in the section. The chamber count increases by the chamber count on that section. For nine and ten terms, summing the 110 and 170 archived orbit contributions respectively gives $f_0-1,f_1,\ldots,f_{g-3}$. The initial chamber supplies the missing one. The identity $\sum_{r=0}^{g-2}(-1)^r f_r=1$ gives the last entry $f_{g-2}$. The archive instructions and the completed ten-term report are in \texttt{REPRODUCE.md} and \texttt{data/REPORT-g10.json}.

\subsection{Extending ten-term orders to eleven terms}
A strict ten-term order ranks all $\binom{10}{2}=45$ represented distances. The new last gap $d_{10,11}$ can lie in any of the 46 open intervals these distances cut out on the positive real line. For each old order and each such interval the old comparisons and the bounds on the gap define a single nonempty convex region. This gives $46S_{10}$ regions before the remaining comparisons are imposed.

The intervals ending at term 11 are nested. Cancelling common gaps in comparisons with old intervals leaves $d_{ab}=d_{c,11}$, with $1\le a<b\le c\le10$. The case $c=10$ is already included among the 45 comparisons with the last gap. The other $\sum_{c=2}^{9}\binom c2=120$ hyperplanes are inserted in increasing $c$, then decreasing $a$, then increasing $b$. Each adds the number of regions into which the preceding hyperplanes divide its section of the positive cone. Their sum for fixed $(b,c)$ is $R_{bc}$.

On each of these hyperplanes $x_a=x_b+x_c-x_{11}$. Delete $x_a$ and write $y_1<\cdots<y_{10}$ for the remaining positions. The deleted position is recovered as $w=y_{b-1}+y_{c-1}-y_{10}$. For a fixed $a$, insert $w$ in slot $a$ and restrict all preceding comparisons by this substitution. Deletion and insertion are inverse on that slot. For each $(b,c)$ the $b-1$ slots are disjoint, since each is specified by the position of $w$ among the $y_i$. Their counts give the group contribution. With numbering from one, the index of $(a,b,c)$ is $\binom c3+\binom{c-a}{2}+b-a$. The 36 group totals give
\[
 S_{11}=46S_{10}+\sum_{c=2}^{9}\sum_{b=2}^{c}R_{bc}
 =5\,473\,918\,942\,112+20\,262\,772\,407\,016
 =25\,736\,691\,349\,128.
\]

The file \texttt{data/global-g11.dat} specifies the restricted comparisons for all 36 groups. The C++ worker counts their regions. The Lean checker matches the wall indices for each group against the formula above and verifies the sum of the recorded counts. The four final section counts also recover the same total from a saved subtotal.

For each strict ten-term order, setting the new gap equal to one of the 45 old distances gives 45 distinct extensions with a tie. For each old order already containing a tie, the nine distances from the first term to the other terms are distinct. The new gap can equal any of those nine values or lie in any of the ten open intervals they delimit. The old tie persists in all 19 choices. Extensions of different old orders remain distinct on restriction to the first ten terms. Thus
\[
 T_{11}\ge 45S_{10}+19T_{10}=146\,079\,584\,130\,081.
\]
Combined with the strict count, this gives $T_{11}/(S_{11}+T_{11})>0.8502$. The exact share also depends on the eleven-term faces of even positive codimension.

\subsection{Minimum widths}
For $g=2,\ldots,12$, the minimum widths $G_{\min}$ in the article's count table have respectively
\[
 1,\ 1,\ 2,\ 3,\ 6,\ 15,\ 28,\ 56,\ 110,\ 224,\ 446
\]
decimal digits. The Lean module \texttt{WidthValues} contains the full integers from three through twelve terms and checks them by iterated least common multiples.
\subsection{The four-term characteristic polynomial}
The four-term arrangement has 21 hyperplanes and 240 chambers across the 24 orders of the coordinates. To identify its essential arrangement with $\mathcal A(21,240)_3$ of \citet[Tables~5 and~9]{cuntz}, set $x_4=0$. Left-multiply each resulting normal column by
\[
\begin{pmatrix}
0&0&1\\-1&0&1\\-2&-1&2
\end{pmatrix}.
\]
After primitive normalization, the columns agree with the 21 entries in their Table~9 up to sign. Table~5 gives the roots $1,9,11$ for this three-dimensional arrangement. Restoring the translation coordinate gives $\chi_4(t)=t(t-1)(t-9)(t-11)$. Hence $|\chi_4(-1)|/4!=240/24=10$ strict MOPMs.